\documentclass[twoside]{article}
\usepackage{latexsym}
\usepackage{pstricks}
\usepackage{amssymb}
\usepackage{amsmath}
\usepackage{amsfonts}
\usepackage{amsthm,array}
\usepackage{array}
\usepackage{epsfig}
\usepackage{graphicx}
\usepackage[numbers,sort&compress]{natbib}

\newtheorem{theorem}{Theorem}[section]
\newtheorem{proposition}{Proposition}[section]
\newtheorem{lemma}{Lemma}[section]
\newtheorem{corollary}{Corollary}[section]

\newtheorem{definition}{Definition}[section]

\newtheorem{remark}{Remark}[section]
\newtheorem{example}{Example}[section]

\newtheorem{remark-definition}{Remark and Definition}[section]
\newtheorem{rem-not}{Remark and Notation}[section]
\begin{document}
\title{\bf Bounds of eigenvalues of interval tensors
%\thanks{ }
}
\date{}
\author{ Li Ye, Yisheng Song\thanks{Corresponding author E-mail: yisheng.song@cqnu.edu.cn}\\
	School of Mathematical Sciences,  Chongqing Normal University, \\
	Chongqing, 401331, P.R. China. \\ Email: neutrino1998@126.com (Ye);  yisheng.song@cqnu.edu.cn (Song)}
%\author{ \thanks{Corresponding author E-mail:  }\\
%{\small\textit{$^{a} ,}} \\
%{\small\textit{ }}\\
%{\small\textit{$^{b}$}}\\
%{\small\textit{ }}
%}
\maketitle

{\noindent\bf Abstract.} Interval tensors, whose entries are known only within prescribed entry-wise intervals, model tensor data subject to uncertainty. This paper mainly studies bounds of their eigenvalues. For even-order symmetric interval tensors, extremal tensors constructed from eigenvector sign patterns yield tight H-eigenvalue enclosures. For symmetric interval tensors, the extremal Z-eigenvalues are exactly characterized, and for nonnegative ones, the H-eigenvalue upper bound is attained at the upper bound tensor. Since these require exponentially many extremal tensors, a slice-symmetrization technique for third-order interval tensors provides polynomial-time computable bounds for the H-eigenvalues, the Z-spectral radius, and the C-spectral radius, using only the centre and radius matrices of the frontal slices, for arbitrary entry-dependent intervals. These conclusions  are applied to establish  a checkable sufficient condition for interval strong M-tensors and an upper bound for the C-spectral radius of piezoelectric-type interval tensors. Moreover, several examples verify the effectiveness.

\vspace{.3cm}
\vspace{.3cm}


\section{Introduction}
\setcounter{section}{1}
Tensor eigenvalue problems have attracted considerable attention in recent decades. The concepts of H-eigenvalues and Z-eigenvalues of real tensors were introduced by Qi \cite{q2005} and, independently, by Lim from a variational viewpoint \cite{lim2005}. Since then, tensor eigenvalues have found applications in a wide range of fields, including multivariate polynomial minimization in signal processing \cite{b1}, the analysis of the boundedness from below of scalar potentials arising in particle physics \cite{b2}, the stability analysis of multidimensional filters \cite{b4}, and the tensor complementarity problem (TCP) \cite{b3,bhw2016}. For nonnegative tensors, the classical Perron-Frobenius theorem was extended by Chang, Pearson and Zhang \cite{cpz2008} and further refined by Yang and Yang \cite{yy2010}, showing in particular that the spectral radius of a nonnegative tensor is attained as an H-eigenvalue with a nonnegative eigenvector. A systematic account of the spectral theory of tensors and special tensors can be found in the monograph of Qi and Luo \cite{ql2017}. On the computational side, the shifted power method of Kolda and Mayo \cite{km2011} provides an efficient tool for computing tensor eigenpairs.

Within this framework, structured tensors play a distinguished role. M-tensors were introduced by Zhang, Qi and Zhou \cite{zq2014} and further developed by Ding, Qi and Wei \cite{dqw2013}, they are closely related to the solvability of tensor complementarity problems \cite{b3, zq2014, dqw2013}. The properties of various classes of structured tensors were studied systematically by Song and Qi \cite{sq2015}. P-tensors and P0-tensors were investigated by Ding, Luo and Qi \cite{dlq2018} in connection with the tensor complementarity problem. B-tensors provide checkable sufficient conditions for the positive definiteness of even-order symmetric tensors. In particular, every even-order symmetric B-tensor is positive definite \cite{qs2014}. Double B-tensors and quasi-double B-tensors were introduced by Li and Li \cite{cy2015}. Structured tensors also play a central role in the numerical solution of multilinear systems, which can be solved efficiently when the involved tensors are M-tensors \cite{dw2016}. Interval tensors arise naturally when the coefficients of such systems are subject to uncertainty \cite{boz2020}.

In many practical situations the entries of a tensor cannot be determined exactly, they may be affected by measurement errors, round-off errors or other sources of uncertainty. A natural and widely adopted model is the interval model, in which each entry is only known to belong to a prescribed entry-wise interval, see Moore, Kearfott and Cloud \cite{mkc2009} for a comprehensive account of interval analysis. For matrices, eigenvalue bounds of interval matrices have been studied by Rohn \cite{r1998} and Hertz \cite{h1992}. The concept of an interval tensor was introduced by Bozorgmanesh, Hajarian and Chronopoulos \cite{boz2020} in the context of solving multilinear systems, and further developed by Rahmati and Tawhid \cite{sr2020}, who investigated intervals and sets of hypermatrices, and by Beheshti, Fathi and Zangiabadi \cite{bf2022}, who studied various structured interval tensor classes. Interval extensions of structured matrix classes have also received considerable attention, Lorenc \cite{lm2023} studied $B_{\pi}^R$-matrices, B-matrices and doubly B-matrices in the interval setting, and Ye and Song \cite{ys2026} characterized interval B-tensors and interval double B-tensors. Regarding spectral properties, Cui and Zhang \cite{CZ2023} established bounds of the H-eigenvalues of interval tensors whose entries share a common interval, and Li, Chen, Li and Zhao \cite{lcz2020} derived bounds of the eigenvalues of third-order tensors via the minimax eigenvalue of symmetric matrices.

In this paper we study bounds of eigenvalues of interval tensors. We first construct, according to the sign patterns of the eigenvectors, extremal tensors that yield tight enclosures for the H-eigenvalues of even-order symmetric interval tensors and exactly characterize the extremal Z-eigenvalues of symmetric interval tensors. In contrast to \cite{CZ2023}, our results apply to interval tensors with arbitrary entry-dependent intervals. In particular, for nonnegative interval tensors the upper bound of the H-eigenvalues is attained at the upper bound tensor of the interval. Since the tight enclosures and the exact extremal values require the evaluation of the eigenvalues of exponentially many extremal tensors, we further propose a slice-symmetrization technique for third-order interval tensors and derive bounds of the H-eigenvalues, the Z-spectral radius and the C-spectral radius that depend only on the eigenvalues and spectral radii of the centre and radius matrices constructed from the frontal slices. These bounds are computable in polynomial time and do not require the entries of the interval tensor to share a common interval. As applications, we obtain a checkable sufficient condition for an interval Z-tensor to be an interval strong M-tensor, and an upper bound for the C-spectral radius of piezoelectric-type interval tensors, which is useful for the conservative design and robust evaluation of piezoelectric materials \cite{lcz2020,cjq2023}.

The remainder of this paper is organized as follows. In Section 2, we recall the necessary definitions and preliminary results on tensor eigenvalues, interval tensors and related structured tensors. In Section 3, we establish tight enclosures for the H-eigenvalues and exact extremal values of the Z-eigenvalues of general interval tensors. In Section 4, we develop the slice-symmetrization technique for third-order interval tensors and derive computable bounds for their eigenvalues and spectral radii. In Section 5, we present numerical examples, and in Section 6, we conclude the paper.
\section{Preliminaries}
\setcounter{section}{2}
Let $T_{m,n}$ denote the set of all real $m$-th order $n$-dimensional
tensors, and let $[n]:=\{1,2,\dots,n\}$. If the entries $a_{i_1i_2\cdots i_m}$ of a tensor $\mathcal{A}\in T_{m,n}$ remain unchanged under any permutation of their indices, then $\mathcal{A}$ is called a symmetric tensor.

For a tensor
$\mathcal{A}=(a_{i_1i_2\cdots i_m})\in T_{m,n}$ and a vector $\mathbf{x}=(x_1,x_2,\cdots,x_n)^{\top}\in\mathbb{R}^{n}$, the product $\mathcal{A}\mathbf{x}^{m-1}\in\mathbb{R}^{n}$ is defined component-wise by
\begin{equation*}
(\mathcal{A} \mathbf{x}^{m-1})_{i_1}=\sum_{i_2,\dots,i_m\in[n]}a_{i_1i_2\cdots i_m}x_{i_2}\cdots x_{i_m},
\end{equation*}
and we write $\mathbf{x}^{[m-1]}:=(x_1^{m-1},x_2^{m-1},\cdots,x_n^{m-1})^{\top}$.
Moreover,
$$\mathcal{A}\mathbf{x}^{m}=\sum_{i_1,\dots,i_m\in[n]}a_{i_1\cdots i_m}x_{i_1}\cdots x_{i_m}$$
is the homogeneous polynomial associated with $\mathcal{A}$.

\begin{definition}\textup{\cite{q2005}}
A real number $\lambda_H(\mathcal{A})$ is called an H-eigenvalue of $\mathcal{A}\in T_{m,n}$
if there exists a nonzero vector $\mathbf{x}\in\mathbb{R}^{n}$ such that
\begin{equation*}
\mathcal{A} \mathbf{x}^{m-1}=\lambda_H(\mathcal{A}) \mathbf{x}^{[m-1]},
\end{equation*}
the vector $\mathbf{x}$ is called an H-eigenvector associated with $\lambda_H(\mathcal{A})$. The set of all
H-eigenvalues of $\mathcal{A}$ is denoted by $\sigma_H(\mathcal{A})$, and the
H-spectral radius of $\mathcal{A}$ is defined as
$\rho_H(\mathcal{A}):=\max\{|\lambda_H(\mathcal{A})|:\lambda_H(\mathcal{A})\in\sigma_H(\mathcal{A})\}$.
\end{definition}

\begin{definition}\textup{\cite{q2005,lim2005}}
A real number $\lambda_Z(\mathcal{A})$ is called a Z-eigenvalue of $\mathcal{A}\in T_{m,n}$
if there exists a unit vector $\mathbf{x}\in\mathbb{R}^{n}$ with $\mathbf{x}^{\top}\mathbf{x}=1$ such that
\begin{equation*}
\mathcal{A} \mathbf{x}^{m-1}=\lambda_Z(\mathcal{A}) \mathbf{x}.
\end{equation*}
The set of all Z-eigenvalues of $\mathcal{A}$ is denoted by $\sigma_Z(\mathcal{A})$, and the
Z-spectral radius of $\mathcal{A}$ is defined as
$\rho_Z(\mathcal{A}):=\max\{|\lambda_Z(\mathcal{A})|:\lambda_Z(\mathcal{A})\in\sigma_Z(\mathcal{A})\}$.
\end{definition}
For a tensor $\mathcal{A}$ we denote by $\lambda_{H \max}(\mathcal{A})$ and $\lambda_{H \min}(\mathcal{A})$ the largest and smallest real H-eigenvalues (whenever they exist), and by $\lambda_{Z \max}(\mathcal{A})$ and $\lambda_{Z \min}(\mathcal{A})$ the largest and smallest Z-eigenvalues.
\begin{definition}\textup{\cite{zq2014}}
A tensor $\mathcal{A}\in T_{m,n}$ is called a Z-tensor if all its
off-diagonal entries are non-positive.
$\mathcal{A}$ is called an M-tensor if there exist a nonnegative tensor $\mathcal{B}$ and a positive real number $s\geq \rho_H(\mathcal{B})$ such that $\mathcal{A}=s\mathcal{I}-\mathcal{B}$, where $\mathcal{I}\in T_{m,n}$ is a tensor whose diagonal entries are $1$ and whose off-diagonal entries are $0$. If $s>\rho_H(\mathcal{B})$, then $\mathcal{A}$ is called a strong M-tensor.
\end{definition}
The following classical characterization of strong M-tensors, which will be used in Section 5, reduces the strong M-property to a spectral condition on the $H$-eigenvalues.
\begin{lemma}\textup{\cite{zq2014}}\label{l2.1}
A Z-tensor is a strong M-tensor if and only if all its H-eigenvalues are positive.
\end{lemma}
\begin{definition}\textup{\cite{boz2020}}
An interval tensor $\mathcal{A}^{I}=[\underline{\mathcal{A}},\overline{\mathcal{A}}]\subset T_{m,n}$
is the family of all tensors $\mathcal{A}=(a_{i_1i_2\cdots i_m})\in T_{m,n}$ satisfying
$$\underline{a}_{i_1i_2\cdots i_m}\leq a_{i_1i_2\cdots i_m}\leq
\overline{a}_{i_1i_2\cdots i_m},\qquad \forall\, i_1,i_2,\dots,i_m\in[n].$$
The centre tensor $\mathcal{A}_c=((a_c)_{i_1i_2\cdots i_m})$ and the radius tensor $\mathcal{A}_{\Delta}=((a_{\Delta})_{i_1i_2\cdots i_m})$ of $\mathcal{A}^{I}$ are defined
respectively by
$$\mathcal{A}_c=\frac{\underline{\mathcal{A}}+\overline{\mathcal{A}}}{2},\qquad
\mathcal{A}_{\Delta}=\frac{\overline{\mathcal{A}}-\underline{\mathcal{A}}}{2}.$$
$\mathcal{A}^I$ is said to be symmetric if both $\mathcal{A}_c$ and $\mathcal{A}_\Delta$ are symmetric.
\end{definition}
\begin{remark}\label{r2.1}
There exist non-symmetric tensors in a symmetric interval tensor unless all of the off-diagonal entries of $\mathcal{A}_\Delta$ are zero.
\end{remark}

\begin{definition}\label{def1}\textup{\cite{q2005,sr2020,boz2020}}
Let $m$ be even. A tensor $\mathcal{A}\in T_{m,n}$ is called positive semi-definite if the associated homogenous polynomial $\mathcal{A}\mathbf{x}^m$ is nonnegative on ${\mathbb{R}}^n\setminus\{\mathbf{0}\}$. An interval tensor $\mathcal{A}^I\subset T_{m,n}$ is called positive semi-definite if every member of $\mathcal{A}^I$ is positive semi-definite.
\end{definition}
\begin{definition}\textup{\cite{bf2022,sr2020,boz2020}}
An interval tensor $\mathcal{A}^{I}$ is called an interval Z-tensor if every
$\mathcal{A}\in\mathcal{A}^{I}$ is a Z-tensor. An interval tensor $\mathcal{A}^{I}$ is called a
interval strong M-tensor if every $\mathcal{A}\in\mathcal{A}^{I}$ is a strong M-tensor.
\end{definition}

We shall repeatedly use the following facts for symmetric matrices.

\begin{lemma}\textup{\cite{lcz2020}}\label{l2.2}
Let $M\in\mathbb{R}^{n\times n}$ be symmetric and let $\mathbf{x}\in\mathbb{R}^{n}$ be a unit vector,
i.e., $\mathbf{x}^{\top}\mathbf{x}=1$. Then
\begin{equation*}
\lambda_{\min}(M)\leq \mathbf{x}^{\top}M\mathbf{x}\leq\lambda_{\max}(M),
\qquad |\mathbf{x}^{\top}M\mathbf{x}|\leq\rho(M),
\end{equation*}
where $\rho(M)$ is the spectral radius of $M$, and $\lambda_{\min}(M)$ and  $\lambda_{\max}(M)$ are the minimum and maximum eigenvalues of $M$, respectively.
Moreover, if $M$ is positive semi-definite, then
$\lambda_{\min}(M)\geq 0$.
\end{lemma}
The C-eigenvalues of third-order tensors play an important role in the analysis of piezoelectric crystals, we recall their definition together with the corresponding interval setting.
\begin{definition}\label{defc}\textup{\cite{cjq2023}}
A tensor $\mathcal{A}\in T_{3,n}$ is called a piezoelectric-type tensor if all
its frontal slices $\mathcal{A}_{i::}$, $i\in[n]$, are symmetric matrices. A real number $\lambda_C(\mathcal{A})$ is called a C-eigenvalue of $\mathcal{A}$ if there exist unit vectors $\mathbf{x},\mathbf{y}\in\mathbb{R}^{n}$
satisfying
\begin{equation*}
\mathcal{A} \mathbf{y}^{2}=\lambda_C(\mathcal{A}) \mathbf{x},\qquad \mathcal{A} \mathbf{x} \mathbf{y}=\lambda_C(\mathcal{A})\mathbf{y},
\end{equation*}
where $(\mathcal{A} \mathbf{x} \mathbf{y})_k:=\sum_{i,j\in[n]}a_{ijk}x_iy_j$. The C-spectral radius is defined by $\rho_C(\mathcal{A}):=\max\{|\lambda_C(\mathcal{A})|:\lambda_C(\mathcal{A})\in\sigma_C(\mathcal{A})\}$, where $\sigma_C(\mathcal{A})$
is the set of all C-eigenvalues of $\mathcal{A}$.
\end{definition}
\begin{definition}
An interval tensor $\mathcal{A}^{I}$ is called an interval piezoelectric-type tensor if it is the family of piezoelectric-type tensors within the given entry-wise bounds, i.e.,
$$\mathcal{A}^{I}:=\big\{\mathcal{A}\in T_{3,n}:\ \underline{a}_{ijk}\leq a_{ijk}\leq \overline{a}_{ijk},\ a_{ijk}=a_{ikj}\ \text{for all }i,j,k\in[n]\big\},$$
where both $\underline{\mathcal{A}}=(\underline{a}_{ijk})$ and $\overline{\mathcal{A}}=(\overline{a}_{ijk})$ are piezoelectric-type tensors.
\end{definition}
\begin{remark}
Since an interval tensor $[\underline{\mathcal{A}},\overline{\mathcal{A}}]$ contains, in general, tensors whose slices
are not symmetric, only the symmetric sub-family above is considered.
\end{remark}

\section{Bounds of eigenvalues of general interval tensors}
\setcounter{section}{3}
In this section we establish tight enclosures for the H-eigenvalues of even-order symmetric interval tensors and exactly characterize the extremal Z-eigenvalues of symmetric interval tensors, and show that the upper bound of the H-eigenvalues of nonnegative interval tensors is attained, by constructing extremal tensors according to the sign pattern of the eigenvectors.

Nonnegative tensors and even-order real symmetric tensors always admit H-eigenvalues (see \cite{ql2017,q2005,CZ2023}), hence the H-eigenvalues in
Theorem \ref{thm1} are well defined for the two classes of interval tensors considered there. As for the Z-eigenvalues, they are exactly the
critical values of the multilinear form $\mathcal{A} \mathbf{y}^{m}$ on the unit sphere
$\{\mathbf{y}\in\mathbb{R}^{n}:\|\mathbf{y}\|_2=1\}$, so $\lambda_{Z\max}(\mathcal{B}^{\mathbf{z}})$ and
$\lambda_{Z\min}(\mathcal{C}^{\mathbf{z}})$ in Theorem \ref{thm2} are always well
defined for every extremal tensor \cite{ql2017}.

Set $Y= \{\mathbf{z}\in \mathbb{R}^n:|z_j|=1 \mbox{ for } j=1,\cdots,n\}$. For each $\mathbf{z}\in Y$, denote $S^{\mathbf{z}}:=\{i:z_i>0,i\in[n]\}$, and $\overline{S}^{\mathbf{z}}:=[n]\setminus S^{\mathbf{z}}$. Let
$$q^{\mathbf{z}}(i_1,i_2,\cdots,i_m):=|\{r\in[m]:i_r\in\overline{S}^{\mathbf{z}}\}|$$
be the number of indices among $i_1,i_2,\cdots,i_m$, counted with multiplicity, that belong to $\overline{S}^{\mathbf{z}}$.

For an interval tensor $\mathcal{A}^I=[\underline{\mathcal{A}},\overline{\mathcal{A}}]$ in $T_{m,n}$ and a vector $\mathbf{z}\in Y$, define $\mathcal{B}^{\mathbf{z}}=(b_{i_1i_2\cdots i_m}^{\mathbf{z}})$ and $\mathcal{C}^{\mathbf{z}}=(c_{i_1i_2\cdots i_m}^{\mathbf{z}})$ as
\begin{align*}
  b_{i_1i_2\cdots i_m}^{\mathbf{z}}=\begin{cases}
\overline{a}_{i_1i_2\cdots i_m},\ \ q^{\mathbf{z}}(i_1,i_2,\cdots,i_m) \mbox{ is even},\\
\underline{a}_{i_1i_2\cdots i_m},\ \ q^{\mathbf{z}}(i_1,i_2,\cdots,i_m) \mbox{ is odd},
\end{cases}
\end{align*}
and
\begin{align*}
  c_{i_1i_2\cdots i_m}^{\mathbf{z}}=\begin{cases}
\underline{a}_{i_1i_2\cdots i_m},\ \ q^{\mathbf{z}}(i_1,i_2,\cdots,i_m) \mbox{ is even},\\
\overline{a}_{i_1i_2\cdots i_m},\ \ q^{\mathbf{z}}(i_1,i_2,\cdots,i_m) \mbox{ is odd},
\end{cases}
\end{align*}
respectively.
Obviously, for each vector $\mathbf{z}\in Y$, $\mathcal{B}^{\mathbf{z}}, \mathcal{C}^{\mathbf{z}}\in\mathcal{A}^I$, and both $\mathcal{B}^{\mathbf{z}}$ and $\mathcal{C}^{\mathbf{z}}$ are symmetric (nonnegative) tensors when $\mathcal{A}^I$ is a symmetric (nonnegative) interval tensor.

The two families of extremal tensors are closely related, their sizes are recorded in the following remark, which will be used to quantify the computational cost of the enclosures
\begin{remark}\label{rem3.1}
For odd $m$, the two sets $\{\mathcal{B}^{\mathbf{z}}:\mathbf{z}\in Y\}$ and $\{\mathcal{C}^{\mathbf{z}}:\mathbf{z}\in Y\}$ coincide, since $\mathcal{B}^{\mathbf{z}}=\mathcal{C}^{-\mathbf{z}}$ for every $\mathbf{z}\in Y$. In all cases each of the two sets contains at most $2^n$ distinct elements, and for even $m$ this number is  at most $2^{n-1}$, since $\mathcal{B}^{\mathbf{z}}=\mathcal{B}^{\mathbf{-z}}$ and $\mathcal{C}^{\mathbf{z}}=\mathcal{C}^{\mathbf{-z}}$.
\end{remark}
We now show that the extremal tensors $\mathcal{B}^{\mathbf{z}}$ and $\mathcal{C}^{\mathbf{z}}$ yield tight enclosures for the $H$-spectrum of the interval family. The key observation is that, for an $H$-eigenvector with sign pattern $\mathbf{z}$, the sign-adjusted entries of $\mathcal{B}^{\mathbf{z}}$ (resp. $\mathcal{C}^{\mathbf{z}}$) dominate those of $\mathcal{A}$ in the evaluation of the homogeneous polynomial, which leads to the following enclosure.
\begin{theorem}\label{thm1}
Let $m$ be even, and let $\mathcal{A}^I=[\underline{\mathcal{A}},\overline{\mathcal{A}}]$ be a symmetric interval tensor or a nonnegative interval tensor in $T_{m,n}$. Then,
$$\sigma_{H}(\mathcal{A}^I)\subset[\alpha_H,\beta_H],$$
where $\alpha_H=\min\limits_{\mathbf{z}\in Y}\min\{\mathcal{C}^z\mathbf{y}^m:\sum\limits_{i=1}^ny_i^m=1\}$, $\beta_H=\max\limits_{\mathbf{z}\in Y}\max\{\mathcal{B}^z\mathbf{y}^m:\sum\limits_{i=1}^ny_i^m=1\}$, and $\sigma_{H}(\mathcal{A}^I):=\bigcup\limits_{\mathcal{A}\in\mathcal{A}^I}\sigma_{H}(\mathcal{A})$.
\end{theorem}
\begin{proof}
Suppose $\mathcal{A}\in\mathcal{A}^I$ is a tensor which has an H-eigenvalue. Let $\lambda_{H\max}(\mathcal{A})$ be the largest real H-eigenvalue of
$\mathcal{A}$ and let $\mathbf{x}\in\mathbb{R}^n$ be a corresponding H-eigenvector normalized by $\sum_{i=1}^n x_i^m=1$. This normalization is feasible since $m$ is even. By the eigenvalue equation
$$\mathcal{A}\mathbf{x}^{m-1}=\lambda_{H\max}(\mathcal{A})\mathbf{x}^{[m-1]}$$
and the identity
$$\mathcal{A}\mathbf{x}^m= \mathbf{x}^{\top}\mathcal{A}\mathbf{x}^{m-1},$$
we obtain
$$\lambda_{H\max}(\mathcal{A})=\mathcal{A}x^m.$$
Set $\mathbf{z}=\mbox{sgn}(\mathbf{x})=(\mbox{sgn}(x_1),\mbox{sgn}(x_2),\cdots,\mbox{sgn}(x_n))^{\top}$ with
$$\mbox{sgn}(x_i)=\begin{cases}
\  \ 1,\ \ x_i\geq0,\\
-1,\mbox{ otherwise}.
\end{cases}$$
%By the definition of $\mathcal{B}^\mathbf{z}$, 

\textbf{Case 1.} When $q^{\mathbf{z}}(i_1,i_2,\cdots,i_m) $ is even, then $x_{i_1}x_{i_2}\cdots x_{i_m}\geq0$, and
$$a_{i_1i_2\cdots i_m}x_{i_1}x_{i_2}\cdots x_{i_m}\leq\overline{a}_{i_1i_2\cdots i_m}x_{i_1}x_{i_2}\cdots x_{i_m}=b^{\mathbf{z}}_{i_1i_2\cdots i_m}x_{i_1}x_{i_2}\cdots x_{i_m}.$$

\textbf{Case 2.} When $q^{\mathbf{z}}(i_1,i_2,\cdots,i_m)$ is odd, then $x_{i_1}x_{i_2}\cdots x_{i_m}<0$, and
$$a_{i_1i_2\cdots i_m}x_{i_1}x_{i_2}\cdots x_{i_m}\leq\underline{a}_{i_1i_2\cdots i_m}x_{i_1}x_{i_2}\cdots x_{i_m}=b^{\mathbf{z}}_{i_1i_2\cdots i_m}x_{i_1}x_{i_2}\cdots x_{i_m}.$$
To sum up, we have
$$\mathcal{A}\mathbf{x}^m=\sum\limits_{i_1,i_2,\cdots,i_m=1}^n a_{i_1i_2\cdots i_m}x_{i_1}x_{i_2}\cdots x_{i_m}\leq\sum\limits_{i_1,i_2,\cdots,i_m=1}^n b^{\mathbf{z}}_{i_1i_2\cdots i_m}x_{i_1}x_{i_2}\cdots x_{i_m}=\mathcal{B}^{\mathbf{z}}\mathbf{x}^m.$$
Hence $\lambda_{H\max}(\mathcal{A})=\mathcal{A}\mathbf{x}^m\leq\mathcal{B}^{\mathbf{z}}\mathbf{x}^m$. Since $m$ is
even, $\max\{\mathcal{B}^z\mathbf{y}^m:\sum\limits_{i=1}^ny_i^m=1\}$ is well defined for all $\mathbf{z}\in Y$, and
$$\lambda_{H\max}(\mathcal{A})\leq\mathcal{B}^{\mathbf{z}} \mathbf{x}^m\leq\max\{\mathcal{B}^z\mathbf{y}^m:\sum\limits_{i=1}^ny_i^m=1\}
\leq\max_{\mathbf{z}\in Y}\max\{\mathcal{B}^z\mathbf{y}^m:\sum\limits_{i=1}^ny_i^m=1\}=\beta_H,$$
which proves the upper bound.

Similarly, let $\lambda_{H\min}(\mathcal{A})$ be the smallest real H-eigenvalue with eigenvector $\underline{\mathbf{x}}\in\mathbb{R}^n$,
$\sum_{i=1}^n\underline{x}_i^m=1$, so that
$$\lambda_{H\min}(\mathcal{A})=\mathcal{A}\underline{\mathbf{x}}^m.$$
Set
$\mathbf{z}'=\mbox{sgn}(\underline{\mathbf{x}})$. By the definition of $\mathcal{C}^{\mathbf{z}'}$,
$\underline{x}_{i_1}\underline{x}_{i_2}\cdots \underline{x}_{i_m}\geq0$ when $q^{\mathbf{z}'}(i_1,i_2,\cdots,i_m)$ is even, then
$$a_{i_1i_2\cdots i_m}\underline{x}_{i_1}\underline{x}_{i_2}\cdots \underline{x}_{i_m}\geq\underline{a}_{i_1i_2\cdots i_m}\underline{x}_{i_1}\underline{x}_{i_2}\cdots \underline{x}_{i_m}=c^{\mathbf{z}'}_{i_1i_2\cdots i_m}\underline{x}_{i_1}\underline{x}_{i_2}\cdots \underline{x}_{i_m}.$$
While $\underline{x}_{i_1}\underline{x}_{i_2}\cdots \underline{x}_{i_m}<0$ when $q^{\mathbf{z}'}(i_1,i_2,\cdots,i_m)$ is odd, then
$$a_{i_1i_2\cdots i_m}\underline{x}_{i_1}\underline{x}_{i_2}\cdots \underline{x}_{i_m}\geq\overline{a}_{i_1i_2\cdots i_m}\underline{x}_{i_1}\underline{x}_{i_2}\cdots \underline{x}_{i_m}=c^{\mathbf{z}'}_{i_1i_2\cdots i_m}\underline{x}_{i_1}\underline{x}_{i_2}\cdots \underline{x}_{i_m}.$$
Thus,
$$\mathcal{A}\underline{\mathbf{x}}^m=\sum\limits_{i_1,i_2,\cdots,i_m=1}^n a_{i_1i_2\cdots i_m}\underline{x}_{i_1}\underline{x}_{i_2}\cdots \underline{x}_{i_m}\geq\sum\limits_{i_1,i_2,\cdots,i_m=1}^n c^{\mathbf{z}'}_{i_1i_2\cdots i_m}\underline{x}_{i_1}\underline{x}_{i_2}\cdots \underline{x}_{i_m}=\mathcal{C}^{\mathbf{z}'}\underline{\mathbf{x}}^m.$$
Hence
$$\lambda_{H\min}(\mathcal{A})=\mathcal{A}\underline{\mathbf{x}}^m\geq\mathcal{C}^{\mathbf{z}'}\underline{\mathbf{x}}^m
\ge\min\{\mathcal{C}^z\mathbf{y}^m:\sum\limits_{i=1}^ny_i^m=1\}\geq\min_{\mathbf{z}\in Y}\min\{\mathcal{C}^z\mathbf{y}^m:\sum\limits_{i=1}^ny_i^m=1\}=\alpha_H,$$
which proves the lower bound.
\end{proof}
\begin{remark}
If $\mathcal{A}^I$ is an even-order symmetric interval tensor, then every
$\mathcal{B}^z$ and $\mathcal{C}^z$ is symmetric, and the variational characterization of H-eigenvalues gives $\beta_H=\max_{\mathbf{z}\in Y}\max\{\mathcal{B}^{\mathbf{z}}\mathbf{y}^m:\sum\limits_{i=1}^ny_i^m=1\}=\max_{\mathbf{z}\in Y}\lambda_{H\max}(\mathcal{B}^{\mathbf{z}})$ and $\alpha_H=\min_{\mathbf{z}\in Y}\min\{\mathcal{C}^{\mathbf{z}}\mathbf{y}^m:\sum\limits_{i=1}^ny_i^m=1\}=\min_{\mathbf{z}\in Y}\lambda_{H\min}(\mathcal{C}^{\mathbf{z}})$.
%If $\mathcal{A}^I$ is nonnegative, then by the Perron--Frobenius theorem for nonnegative tensors, $\rho_H(\mathcal{B}^z)$ is an %H-eigenvalue of $\mathcal{B}^z$, so $\lambda_{H\max}(\mathcal{B}^z)=\rho_H(\mathcal{B}^z)$; together with the comparison lemma this yields %$\lambda_{H\max}(\mathcal{A})=\rho_H(\mathcal{A})\le\rho_H(\overline{\mathcal{A}})$ for every $\mathcal{A}\in\mathcal{A}^I$.
Note, however, that such expressions fail when $\mathcal{B}^{\mathbf{z}}$ and $\mathcal{C}^{\mathbf{z}}$ are nonsymmetric.
\end{remark}
For nonnegative tensors we shall need the following two classical results of Perron-Frobenius type.
\begin{lemma}\label{lpf}\textup{\cite{cpz2008,yy2010}}
Suppose that $\mathcal{A}\in T_{m,n}$ is a nonnegative tensor. Then $(\rho_{H}(\mathcal{A}),\mathbf{x})$ is an H-eigenpair of $\mathcal{A}$ with $\mathbf{x}\geq\mathbf{0}$, $\mathbf{x}\neq\mathbf{0}$.
\end{lemma}
The second lemma records the monotonicity of the $H$-spectral radius with respect to the entry-wise order, which is the key to the upper bound for nonnegative interval tensors.
\begin{lemma}\label{ls}\cite{cpz2008,yy2010}
Let $\mathcal{A},\mathcal{B}\in T_{m,n}$, and let $\mathcal{B}$ be a nonnegative tensor. Then $\rho_{H}(\mathcal{A})\leq\rho_{H}(\mathcal{B})$ if $|\mathcal{A}|\leq \mathcal{B}$.
\end{lemma}
Combining Lemma \ref{lpf} and Lemma \ref{ls} immediately yields the following result for nonnegative interval tensors.
\begin{corollary}\label{c3.1}
Let $\mathcal{A}^I$ be a nonnegative interval tensor in $T_{m,n}$. Then the upper bound for H-eigenvalues of $\mathcal{A}^I$ is $\rho_H(\overline{\mathcal{A}})$, and this upper bound can be attained.
\end{corollary}
\begin{proof}
On the one hand, by Lemma \ref{lpf}, the largest H-eigenvalue
$$\lambda_{H\max}(\mathcal{A})=\rho_{H}(\mathcal{A})$$
for every tensor $\mathcal{A}\in \mathcal{A}^I$, and then,
$$\lambda_{H\max}(\overline{\mathcal{A}})=\rho_{H}(\overline{\mathcal{A}}).$$

On the other hand, according to Lemma \ref{ls},
$$\rho_{H}(\mathcal{A})\leq\rho_{H}(\overline{\mathcal{A}})$$
for every $\mathcal{A}\in\mathcal{A}^{I}$.
Therefore, the upper bound for H-eigenvalues of $\mathcal{A}^I$ is $\rho_H(\overline{\mathcal{A}})$. Since $\overline{\mathcal{A}}\in\mathcal{A}^I$, the upper bound $\rho_H(\overline{\mathcal{A}})$ is attained.
\end{proof}
\begin{remark}
According to Corollary \ref{c3.1}, for nonnegative interval tensors only one extremal tensor $\overline{\mathcal{A}}$ is needed for the upper bound of its H-eigenvalue instead of
$2^{n}$, even if its order is odd. But no analogous simplification is available for the lower bound.
\end{remark}
We next turn to Z-eigenvalues. Since the Z-eigenvalues of a real tensor are exactly the critical values of the multilinear form on the unit sphere, the sign-pattern argument of Theorem \ref{thm1} carries over, and for symmetric interval tensors the extremal Z-eigenvalues of the family are attained at the extremal tensors $\mathcal{B}^{\mathbf{z}}$ and $\mathcal{C}^{\mathbf{z}}$
\begin{theorem}\label{thm2}
Let $\mathcal{A}^I=[\underline{\mathcal{A}},\overline{\mathcal{A}}]$ be a symmetric interval tensor in $T_{m,n}$. Then,
$$\sigma_{Z}(\mathcal{A}^I)\subset[\alpha_Z,\beta_Z],$$
where $\alpha_Z=\min\limits_{\mathbf{z}\in Y}\{\lambda_{Z\min
}(\mathcal{C}^z)\}$, $\beta_Z=\max\limits_{\mathbf{z}\in Y}\{\lambda_{Z\max}(\mathcal{B}^z)\}$, $\sigma_{Z}(\mathcal{A}^I):=\bigcup\limits_{\mathcal{A}\in\mathcal{A}^I}\sigma_{Z}(\mathcal{A})$. In addition, $\lambda_{Z\min}(\mathcal{A}^I):=\min\{\lambda_{Z\min}(\mathcal{A}):\mathcal{A}\in\mathcal{A}^I\}=\alpha_Z$ and $\lambda_{Z\max}(\mathcal{A}^I):=\max\{\lambda_{Z\max}(\mathcal{A}):\mathcal{A}\in\mathcal{A}^I\}=\beta_Z$.
\end{theorem}

\begin{proof}
The proof is analogous to that of Theorem \ref{thm1}. Let $\mathcal{A}\in\mathcal{A}^{I}$
and let $(\lambda_Z(\mathcal{A}),\mathbf{x})$ be a Z-eigenpair of $\mathcal{A}$ with $\mathbf{x}^{\top}\mathbf{x}=1$. Multiplying
the defining equation $\mathcal{A} \mathbf{x}^{m-1}=\lambda_Z(\mathcal{A}) \mathbf{x}$ by $\mathbf{x}^{\top}$ gives
$$\lambda_Z(\mathcal{A})=\mathbf{x}^{\top}\mathcal{A} \mathbf{x}^{m-1}=\mathcal{A} \mathbf{x}^{m}.$$
Set $\mathbf{z}=\mbox{sgn}(\mathbf{x})$. By the same sign-pattern argument as in the proof of
Theorem \ref{thm1}, we have $\mathcal{A} \mathbf{x}^{m}\leq\mathcal{B}^{\mathbf{z}}\mathbf{x}^{m}$. Since
$\|\mathbf{x}\|_2=1$,
$$\lambda_Z(\mathcal{A})=\mathcal{A} \mathbf{x}^{m}\leq\mathcal{B}^{\mathbf{z}}\mathbf{x}^{m}
\leq\max\{\mathcal{B}^{\mathbf{z}}\mathbf{y}^{m}:\ \|\mathbf{y}\|_2=1,\ \mathbf{y}\in\mathbb{R}^{n}\}
=\lambda_{Z\max}(\mathcal{B}^{\mathbf{z}})\leq\beta_{Z},$$
where the equality holds because the Z-eigenvalues of a tensor are exactly
the critical values of the multilinear form $\mathcal{B}^{\mathbf{z}}\mathbf{y}^{m}$ on the
unit sphere, so that the maximum of $\mathcal{B}^{\mathbf{z}}\mathbf{y}^{m}$ over
$\|\mathbf{y}\|_2=1$ is attained at a Z-eigenvector.

Similarly, with $\mathbf{z}'=\mbox{sgn}(\mathbf{x})$ and the extremal tensor $\mathcal{C}^{\mathbf{z}'}$, one
obtains
$$\lambda_Z(\mathcal{A})=\mathcal{A} \mathbf{x}^{m}\geq\mathcal{C}^{\mathbf{z}'}\mathbf{x}^{m}
\geq\min\{\mathcal{C}^{\mathbf{z}'}\mathbf{y}^{m}:\ \|\mathbf{y}\|_2=1,\ \mathbf{y}\in\mathbb{R}^{n}\}
=\lambda_{Z\min}(\mathcal{C}^{\mathbf{z}'})\geq\alpha_{Z}.$$
Thus $\sigma_Z(\mathcal{A}^{I})\subset[\alpha_Z,\beta_Z]$. Since
$\mathcal{B}^{\mathbf{z}},\mathcal{C}^{\mathbf{z}}\in\mathcal{A}^{I}$ for every $\mathbf{z}\in Y$, we have
$\alpha_Z,\beta_Z\in\sigma_Z(\mathcal{A}^{I})$, and therefore
$\lambda_{Z\min}(\mathcal{A}^{I})=\alpha_Z$ and $\lambda_{Z\max}(\mathcal{A}^{I})=\beta_Z$.
\end{proof}

Theorem \ref{thm1} provides theoretically tight bounds for the H-spectrum of even-order symmetric interval tensors and an attained upper bound for the H-spectrum of nonnegative interval tensors, while Theorem \ref{thm2} provides theoretically tight bounds for the Z-spectrum of symmetric interval tensors. However, computing $\alpha_H,\beta_H$ (resp. $\alpha_Z,\beta_Z$) requires evaluating the extremal H-eigenvalues (resp. Z-eigenvalues) of all $2^{n}$ extremal tensors $\mathcal{B}^{\mathbf{z}},\mathcal{C}^{\mathbf{z}}$, $\mathbf{z}\in Y$, which is exponential in the dimension $n$ (reduced to $2^{n-1}$ for even-order tensors by Remark \ref{rem3.1}). For the special case where all entries of the interval tensor share a common interval $[c,d]$, Cui and Zhang \cite{CZ2023} proved that only $n+1$ distinct block tensors need to be considered, so that the bounds can be computed with complexity $4(n+1)(m-1)^2$ via the eigenvalues of some resultant-type matrices. Nevertheless, for general interval tensors with entry-dependent bounds, such a dimension reduction is not available. This motivates the development of polynomial-complexity computable bounds for third-order interval tensors,
which is the subject of the next section.

\section{Bounds of eigenvalues of third-order interval tensors}
\setcounter{section}{4}
For third-order tensors, the $i$-th component of $\mathcal{A}\mathbf{x}^2$ is the quadratic form $\mathbf{x}^{\top}\mathcal{A}_{i}\mathbf{x}$, which depends on the $i$-th frontal slice $\mathcal{A}_{i}$ only through its symmetric part. It is therefore natural to symmetrize each frontal slice first. As we shall see, this step preserves the interval structure of the family and reduces the estimates to the eigenvalues of symmetric interval matrices.

For a tensor $\mathcal{A}\in T_{3,n}$ and $i\in[n]$, we denote
$$S(\mathcal{A})_i:=\frac{\mathcal{A}_{i}+\mathcal{A}_{i}^{\top}}{2}.$$
Then, for an interval tensor $\mathcal{A}^I=[\underline{\mathcal{A}},\overline{\mathcal{A}}]$ in $T_{3,n}$ and $i\in[n]$, let $$S(\mathcal{A}^I)_i:=[S(\underline{\mathcal{A}})_i,S(\overline{\mathcal{A}})_i],$$
and the corresponding centre matrix and radius matrix are
$$S(\mathcal{A}_c)_i=\frac{(\mathcal{A}_c)_{i}+(\mathcal{A}_c)_{i}^{\top}}{2}=\frac{S(\underline{\mathcal{A}})_i+S(\overline{\mathcal{A}})_i}{2},$$
$$S(\mathcal{A}_{\Delta})_i=\frac{(\mathcal{A}_{\Delta})_{i}+(\mathcal{A}_{\Delta})_{i}^{\top}}{2}=\frac{S(\overline{\mathcal{A}})_i-S(\underline{\mathcal{A}})_i}{2}.$$
It is obvious that $S(\mathcal{A}^I)_i$ is a symmetric interval matrix for each $i\in[n]$.

We shall use the following classical bound of Rohn for the eigenvalues of symmetric interval matrices. It will be applied repeatedly to the symmetrized interval slices.
\begin{lemma}\label{l4.3}\textup{\cite{r1998}}
Let $A^I=[A_c-A_{\Delta},A_c+A_{\Delta}]$ be an $n$-dimensional symmetric interval matrix. Then for each eigenvalue $\lambda(A)$ of each $A\in A^I$, we have
$$\lambda_{\min}(A_c)-\rho(A_{\Delta})\leq \mbox{Re}\lambda(A)\leq \lambda_{\max}(A_c)+\rho(A_{\Delta}).$$
\end{lemma}
As a direct consequence, we obtain the following bound on the spectral radius of the symmetric members of an interval matrix family.
\begin{corollary}\label{c4.1}
Let $A^I=[A_c-A_{\Delta},A_c+A_{\Delta}]$ be a $n$-dimensional symmetric interval matrix. Then for every symmetric matrix $A\in A^I$, we have
$$\rho(A)\leq\rho(A_c)+\rho(A_{\Delta}).$$
\end{corollary}
\begin{proof}
For each symmetric matrix $A\in A^I$, there exists an eigenvalue $\lambda(A)$ of $A$ such that
$$|\lambda(A)|=\rho(A).$$
Then, according to Lemma \ref{l4.3},
$$\rho(A)=\lambda(A)\leq \lambda_{\max}(A_c)+\rho(A_{\Delta})\leq\rho(A_c)+\rho(A_{\Delta})$$
when $\lambda(A)\geq0$,
$$\rho(A)=-\lambda(A)\leq -\lambda_{\min}(A_c)+\rho(A_{\Delta})\leq\rho(A_c)+\rho(A_{\Delta})$$
when $\lambda(A)<0$.
\end{proof}
We are now in a position to bound the Z-spectral radius of a third-order interval tensor. The idea is to express each component of $\mathcal{A}\mathbf{x}^2$ through the symmetrized slice $S(\mathcal{A})_i$ and then to estimate the resulting quadratic forms by means of Corollary \ref{c4.1}.
\begin{theorem}\label{th4.2}
Let $\mathcal{A}^I$ be an interval tensor in $T_{3,n}$. Then for every $\mathcal{A}\in\mathcal{A}^I$ which has a Z-eigenvalue,
$$\rho_Z(\mathcal{A})\leq\sqrt{\sum\limits_{i=1}^n(\rho(S(\mathcal{A}_c)_i)+\rho(S(\mathcal{A}_{\Delta})_i))^2}.$$
\end{theorem}
\begin{proof}
For any $\mathcal{A}\in\mathcal{A}^I$ which has a Z-eigenvalue, assume $\lambda_Z(\mathcal{A})$ is a Z-eigenvalue of $\mathcal{A}$, and $\mathbf{x}\in\mathbb{R}^n$ is a unit Z-eigenvector corresponding to $\lambda_Z(\mathcal{A})$.
Then,
\begin{equation}\label{eq4.1}
|\lambda_Z(\mathcal{A})|=\|\lambda_Z(\mathcal{A})\mathbf{x}\|_2=\|\mathcal{A}\mathbf{x}^2\|_2=\sqrt{\sum\limits_{i=1}^n((\mathcal{A}\mathbf{x}^2)_i)^2},
\end{equation}
where $(\mathcal{A}\mathbf{x}^2)_i=\mathbf{x}^{\top}\mathcal{A}_{i}\mathbf{x}=\mathbf{x}^{\top}\frac{\mathcal{A}_{i}+\mathcal{A}_{i}^{\top}}{2}\mathbf{x}=\mathbf{x}^{\top}S(\mathcal{A})_i\mathbf{x}$, for each $i\in[n]$.
As $\mathcal{A}\in\mathcal{A}^I$, then for each $i,j_1,j_2\in[n]$,
$$(S({\mathcal{A}})_i)_{j_1j_2}=\frac{a_{ij_1j_2}+a_{ij_2j_1}}{2}\leq\frac{\overline{a}_{ij_1j_2}+\overline{a}_{ij_2j_1}}{2}=(S({\overline{\mathcal{A}}})_i)_{j_1j_2},$$
and
$$(S({\mathcal{A}})_i)_{j_1j_2}=\frac{a_{ij_1j_2}+a_{ij_2j_1}}{2}\geq\frac{\underline{a}_{ij_1j_2}+\underline{a}_{ij_2j_1}}{2}=(S({\underline{\mathcal{A}}})_i)_{j_1j_2}.$$
Thus, $S({\mathcal{A}})_i\in S({\mathcal{A}^I})_i$. Then according to Corollary \ref{c4.1}, we can deduce that
$$|\mathbf{x}^{\top}S(\mathcal{A})_i\mathbf{x}|\leq\rho(S({\mathcal{A}})_i)\leq \rho(S({\mathcal{A}_c})_i)+\rho(S({\mathcal{A}_\Delta})_i).$$
Therefore, by equation \eqref{eq4.1},
$$|\lambda_Z(\mathcal{A})|=\sqrt{\sum\limits_{i=1}^n(\mathbf{x}^{\top}S(\mathcal{A})_i\mathbf{x})^2}\leq \sqrt{\sum\limits_{i=1}^n(\rho(S(\mathcal{A}_c)_i)+\rho(S(\mathcal{A}_{\Delta})_i))^2}.$$
Since $\lambda$ is arbitrary, then
$$\rho_Z(\mathcal{A})\leq\sqrt{\sum\limits_{i=1}^n(\rho(S(\mathcal{A}_c)_i)+\rho(S(\mathcal{A}_{\Delta})_i))^2}.$$
\end{proof}
If, in addition, some of the symmetrized interval slices are positive semi-definite, a lower bound for the Z-spectral radius can be obtained along the same lines.
\begin{theorem}\label{th4.3}
Let $\mathcal{A}^I$ be an interval tensor in $T_{3,n}$. Suppose there exists an index set $N \subseteq [n]$ such that the symmetric interval matrix $S(\mathcal{A}^I)_i$ is positive semi-definite for each $i\in N$. Then for any $\mathcal{A} \in \mathcal{A}^I$ which has a Z-eigenvalue,
$$\rho_Z(\mathcal{A}) \ge \max_{i \in N} \Big( \lambda_{\min}(S(\mathcal{A}_c)_i) - \rho(S(\mathcal{A}_{\Delta})_i) \Big).$$
\end{theorem}
\begin{proof}
By Lemma \ref{l4.3}, for each positive semi-definite symmetric interval matrix $S(\mathcal{A}^I)_i$, $i\in N$, the minimum eigenvalue of any matrix $S(\mathcal{A})_i\in S(\mathcal{A}^I)_i$ satisfies
$$\lambda_{\min}(S(\mathcal{A})_i) \ge \lambda_{\min}(S(\mathcal{A}_c)_i) - \rho(S(\mathcal{A}_{\Delta})_i).$$
For any unit vector $\mathbf{x}\in\mathbb{R}^n$,
$$\mathbf{x}^\top S(\mathcal{A})_i \mathbf{x} \ge \lambda_{\min}(S(\mathcal{A})_i).$$
By the definition of Z-spectral radius, there exists a Z-eigenpair $(\lambda_*,x_*)$ with $\|x_*\|_2=1$ such that
$$\mathcal{A}x_*^2=\lambda_* x_*,\qquad \rho_Z(\mathcal{A})=|\lambda_*|.$$
Taking the 2-norm of both sides yields
$$\rho_Z(\mathcal{A})=\|\mathcal{A}x_*^2\|_2 \ge \big|(\mathcal{A}x_*^2)_i\big|.$$
By construction of the associated symmetric matrix, $(\mathcal{A}x_*^2)_i = x_*^\top S(\mathcal{A})_i x_*.$ Thus
$$\rho_Z(\mathcal{A}) \ge \big|x_*^\top S(\mathcal{A})_i x_*\big|.$$
Since $S(\mathcal{A}^I)_i$ is positive semi-definite, $x_*^\top S(\mathcal{A})_i x_* \ge 0$. Therefore the absolute value can be removed:
$$\big|x_*^\top S(\mathcal{A})_i x_*\big| = x_*^\top S(\mathcal{A})_i x_* \ge \lambda_{\min}(S(\mathcal{A})_i).$$
Therefore,
$$\rho_Z(\mathcal{A}) \ge \lambda_{\min}(S(\mathcal{A}_c)_i) -\rho(S(\mathcal{A}_\Delta)_i), \quad \forall i\in N.$$
Taking the maximum over all indices $i\in N$, we obtain the desired result.
\end{proof}
\iffalse
\begin{proposition}\label{p4.1}
Let $\mathcal{A}^I$ be an interval tensor in $T_{3,n}$. Then $P_{\mathcal{A}}\in [P_{\underline{\mathcal{A}}},P_{\overline{\mathcal{A}}}]:=P_{\mathcal{A}^I}$ for each $\mathcal{A}\in\mathcal{A}^I$, and $\sigma_H(\mathcal{A}^I)\subset\sigma(P_{\mathcal{A}^I})$.
\end{proposition}
\begin{proof}
Let $\mathcal{A}\in\mathcal{A}^I$. For each $j_1,j_2\in[n]$,
$$(P_{\mathcal{A}})_{j_1j_2}=\sum_{i=1}^n\frac{a_{ij_1j_2}+a_{ij_2j_1}}{2}\leq\sum_{i=1}^n\frac{\overline{a}_{ij_1j_2}+\overline{a}_{ij_2j_1}}{2}=(P_{\overline{\mathcal{A}}})_{j_1j_2},$$
and
$$(P_{\mathcal{A}})_{j_1j_2}=\sum_{i=1}^n\frac{a_{ij_1j_2}+a_{ij_2j_1}}{2}\geq\sum_{i=1}^n\frac{\underline{a}_{ij_1j_2}+\underline{a}_{ij_2j_1}}{2}=(P_{\underline{\mathcal{A}}})_{j_1j_2}.$$
Therefore, $P_{\mathcal{A}}\in P_{\mathcal{A}^I}$. Furthermore, $\sigma_H(\mathcal{A}^I)\subset\sigma(P_{\mathcal{A}^I})$.
\end{proof}
\fi

For the H-eigenvalues it is natural to aggregate the symmetrized slices into a single symmetric matrix, since the homogeneous polynomial $\mathcal{A}\mathbf{x}^3$ can be written as the quadratic form $\mathbf{x}^{\top}P(\mathcal{A})\mathbf{x}$ of the aggregate matrix $\sum_{i\in[n]}S(\mathcal{A})_i$.

For a tensor $\mathcal{A}\in T_{3,n}$, we denote
$$P({\mathcal{A}}):=\sum\limits_{i\in[n]}S({\mathcal{A}})_i.$$
Similarly, for an interval tensor $\mathcal{A}^I=[\mathcal{A}_c-\mathcal{A}_{\Delta},\mathcal{A}_c+\mathcal{A}_{\Delta}]$ in $T_{3,n}$, we denote
%$$P_{\overline{\mathcal{A}}}:=\sum\limits_{i\in[n]}\frac{\overline{\mathcal{A}}_{i::}+\overline{\mathcal{A}}_{i::}^{\top}}{2},\ \ %P_{\underline{\mathcal{A}}}:=\sum\limits_{i\in[n]}\frac{\underline{\mathcal{A}}_{i::}+\underline{\mathcal{A}_{i::}}^{\top}}{2},$$
%$$P_{\mathcal{A}_c}:=\sum\limits_{i\in[n]}\frac{(\mathcal{A}_c)_{i::}+(\mathcal{A}_c)_{i::}^{\top}}{2}, \ \ %P_{\mathcal{A}_{\Delta}}:=\sum\limits_{i\in[n]}\frac{(\mathcal{A}_{\Delta})_{i::}+(\mathcal{A}_{\Delta})_{i::}^{\top}}{2},$$
%and
$$P(\mathcal{A}^I):=[P(\underline{\mathcal{A}}),P(\overline{\mathcal{A}})].$$
and the corresponding centre matrix and radius matrix are
$$P(\mathcal{A}_c)=\sum\limits_{i\in[n]}S(\mathcal{A}_c)_i=\frac{P(\underline{\mathcal{A}})+P(\overline{\mathcal{A}})}{2},$$
$$P(\mathcal{A}_{\Delta})=\sum\limits_{i\in[n]}S(\mathcal{A}_{\Delta})_i=\frac{P(\overline{\mathcal{A}})-P(\underline{\mathcal{A}})}{2}.$$
It is obvious that $P(\mathcal{A}^I)$ is a symmetric interval matrix.
%\begin{remark}
%It can be obtained by straightforward calculation that the centre matrix and radius matrix of $P_{\mathcal{A}^I}$ are exactly %$P_{\mathcal{A}_c}$ and $P_{\mathcal{A}_{\Delta}}$, respectively.
%\end{remark}

The following identity, which is the key observation of this part, expresses every H-eigenvalue of a third-order tensor as a quadratic form of the aggregate matrix $P(\mathcal{A})$.
\begin{lemma}\label{l4.1}\textup{\cite{lcz2020}}
Let $\mathcal{A}$ be a real tensor in $T_{3,n}$ and $\lambda_H(\mathcal{A})$ be any H-eigenvalue of $\mathcal{A}$. Then
$$\lambda_H(\mathcal{A})=\mathbf{x}^{\top}P({\mathcal{A}})\mathbf{x},$$
where $\mathbf{x}\in\mathbb{R}^n$ is a unit H-eigenvector corresponding to $\lambda_H(\mathcal{A})$.
\end{lemma}

\begin{lemma}\label{l4.2}\textup{\cite{lcz2020}}
Let $\mathcal{A}$ be a real tensor in $T_{3,n}$ and $\lambda_H(\mathcal{A})$ be any H-eigenvalue of $\mathcal{A}$. Then
$$\lambda_{\min}(P(\mathcal{A}))\leq\lambda_H(\mathcal{A})\leq\lambda_{\max}(P(\mathcal{A})).$$
\end{lemma}
Since $P(\mathcal{A})\in P(\mathcal{A}^I)$ for every $\mathcal{A}\in\mathcal{A}^I$, Lemma \ref{l4.3} ,Lemma \ref{l4.1} and Lemma \ref{l4.2} together yield the following H-eigenvalue enclosure for the whole interval family.
\begin{theorem}\label{th4.1}
Let $\mathcal{A}^I$ be an interval tensor in $T_{3,n}$. Then
$$\lambda_{\min}(P({\mathcal{A}_c}))-\rho(P({\mathcal{A}_\Delta}))\leq\lambda_H(\mathcal{A})\leq\lambda_{\max}(P({\mathcal{A}_c}))+\rho(P({\mathcal{A}_\Delta}))$$
for each $\mathcal{A}\in\mathcal{A}^I$ which has an H-eigenvalue.
\end{theorem}
\begin{proof}
Suppose $\mathcal{A}\in\mathcal{A}^I$ is a tensor which has an H-eigenvalue $\lambda_H(\mathcal{A})$, and $\mathbf{x}\in\mathbb{R}^n$ is a corresponding unit H-eigenvector. Then by Lemma \ref{l4.1},
$$\lambda_H(\mathcal{A})=\mathbf{x}^{\top}P({\mathcal{A}})\mathbf{x}.$$
As $\mathcal{A}\in\mathcal{A}^I$, then for each $j_1,j_2\in[n]$,
$$(P({\mathcal{A}}))_{j_1j_2}=\sum_{i=1}^n\frac{a_{ij_1j_2}+a_{ij_2j_1}}{2}\leq\sum_{i=1}^n\frac{\overline{a}_{ij_1j_2}+\overline{a}_{ij_2j_1}}{2}=(P({\overline{\mathcal{A}}}))_{j_1j_2},$$
and
$$(P({\mathcal{A}}))_{j_1j_2}=\sum_{i=1}^n\frac{a_{ij_1j_2}+a_{ij_2j_1}}{2}\geq\sum_{i=1}^n\frac{\underline{a}_{ij_1j_2}+\underline{a}_{ij_2j_1}}{2}=(P({\underline{\mathcal{A}}}))_{j_1j_2}.$$
Thus, $P({\mathcal{A}})\in P({\mathcal{A}^I})$. Then according to Lemma \ref{l4.3}, we can deduce that
$$\lambda_{\max}(P({\mathcal{A}}))\leq \lambda_{\max}(P({\mathcal{A}_c}))+\rho(P({\mathcal{A}_\Delta})).$$
Therefore, by Lemma \ref{l4.2},
$$\lambda_H(\mathcal{A})\leq\lambda_{\max}(P({\mathcal{A}_c}))+\rho(P({\mathcal{A}_\Delta})).$$
Similarly, we can obtain that $\lambda_H(\mathcal{A})\geq\lambda_{\min}(P({\mathcal{A}_c}))-\rho(P({\mathcal{A}_\Delta}))$.
\end{proof}

As an application of Theorem \ref{th4.1}, we obtain a checkable sufficient condition for an interval Z-tensor to be an interval strong M-tensor, by Lemma \ref{l2.1} it suffices that the lower bound in Theorem \ref{th4.1} be positive for every member of the family, which is guaranteed by the condition below.
\begin{corollary}\label{c4.2}
Let $\mathcal{A}^I$ be an interval Z-tensor in $T_{3,n}$. Then $\mathcal{A}^I$ is an interval strong M-tensor if
$$\lambda_{\min}(P({\mathcal{A}_c}))-\rho(P({\mathcal{A}_\Delta}))>0.$$
\end{corollary}
\begin{proof}
For every $\mathcal{A}\in\mathcal{A}^I$, Theorem \ref{th4.1} yields
$$\lambda_H(\mathcal{A})\ge\lambda_{\min}(P(\mathcal{A}_c))-\rho(P(\mathcal{A}_\Delta))>0$$
for every H-eigenvalue of $\mathcal{A}$. Since $\mathcal{A}^I$ is an interval Z-tensor, each $\mathcal{A}\in\mathcal{A}^I$ is a Z-tensor, and Lemma \ref{l2.1} implies that $\mathcal{A}$ is a strong M-tensor.
\end{proof}
When the perturbation vanishes, i.e., $\mathcal{A}_{\Delta}=\mathcal{O}$, the bound in
Theorem \ref{th4.1} reduces to
$$\lambda_{\min}(P(\mathcal{A}))\leq\lambda_H(\mathcal{A})\leq\lambda_{\max}(P(\mathcal{A})),$$
which is exactly the deterministic bound of Lemma \ref{l4.2}. Compared with the classical Ger\v{s}gorin-type tensor disk theorem \cite{ql2017}, the bound in
Theorem \ref{th4.1} exploits the internal slice structure of third-order
tensors and typically yields much tighter estimates, especially when the interval contains negative entries \cite{CZ2023}. In addition, unlike the approach
of \cite{CZ2023} which is limited to a common entry-wise interval $[c,d]$, the bounds in Theorem \ref{th4.2}, Theorem \ref{th4.3}, and Theorem \ref{th4.1} are valid for general interval tensors with entry-dependent bounds.

The same technique also yields an upper bound for the H-spectral radius of the interval family, i.e., for the largest modulus of the H-eigenvalues.
\begin{corollary}\label{c4.3}
Let $\mathcal{A}^{I}$ be an interval tensor in $T_{3,n}$. Then for every $\mathcal{A}\in\mathcal{A}^{I}$ which has H-eigenvalues,
\begin{equation*}
\rho_H(\mathcal{A})\leq\rho(P(\mathcal{A}_c))+\rho(P(\mathcal{A}_{\Delta})).
\end{equation*}
\end{corollary}
\begin{proof}
Let $\lambda_H(\mathcal{A})$ be any H-eigenvalue of $\mathcal{A}$ and let $\mathbf{x}$ be a
corresponding unit H-eigenvector. By Lemmas \ref{l4.1}
and \ref{l2.2},
$$|\lambda_H(\mathcal{A})|=|\mathbf{x}^{\top}P(\mathcal{A})\mathbf{x}|\leq\rho(P(\mathcal{A})).$$
As shown in the proof of Theorem \ref{th4.1}, $P(\mathcal{A})\in P(\mathcal{A}^{I})$, so by
Corollary \ref{c4.1},
$\rho(P(\mathcal{A}))\leq\rho(P(\mathcal{A}_c))+\rho(P(\mathcal{A}_{\Delta}))$. Then
$$\rho_H(\mathcal{A})=\max\limits_{\lambda_H(\mathcal{A})\in\sigma_H(\mathcal{A})}|\lambda_H(\mathcal{A})|\leq\rho(P(\mathcal{A}_c))+\rho(P(\mathcal{A}_{\Delta})).$$
\end{proof}

In the following, we extend the slice-symmetrized technique to the C-spectral radius of piezoelectric-type interval tensors, which has a direct physical interpretation, i.e., the largest C-eigenvalue determines the highest piezoelectric coupling constant of the material \cite{cjq2023}.

\begin{theorem}\label{thm4.4}
Let $\mathcal{A}^{I}$ be an interval piezoelectric-type tensor in $T_{3,n}$. Then for
every $\mathcal{A}\in\mathcal{A}^{I}$,
\begin{equation*}
\rho_C(\mathcal{A})\leq
\sqrt{\sum_{i=1}^{n}\big(\rho((\mathcal{A}_c)_{i})+\rho((\mathcal{A}_{\Delta})_{i})\big)^{2}}.
\end{equation*}
\end{theorem}
\begin{proof}
Let $(\lambda_C(\mathcal{A}),\mathbf{x},\mathbf{y})$ be a C-eigentriple of $\mathcal{A}\in\mathcal{A}^{I}$, i.e.,
$\mathcal{A} \mathbf{y}^{2}=\lambda_C(\mathcal{A}) \mathbf{x}$, $\mathcal{A} \mathbf{x} \mathbf{y}=\lambda_C(\mathcal{A}) \mathbf{y}$ with $\|\mathbf{x}\|_2=\|\mathbf{y}\|_2=1$. Taking
the 2-norm in $\mathcal{A} \mathbf{y}^{2}=\lambda_C(\mathcal{A}) \mathbf{x}$ and using $\|\mathbf{x}\|_2=1$ gives
$$|\lambda_C(\mathcal{A})|=\|\mathcal{A} \mathbf{y}^{2}\|_2
=\Big\|\big(\mathbf{y}^{\top}\mathcal{A}_{1}\mathbf{y},\ \dots,\mathbf{y}^{\top}\mathcal{A}_{n}\mathbf{y}\big)\Big\|_2,$$
where the equality holds since $(\mathcal{A} \mathbf{y}^{2})_i=\mathbf{y}^{\top}\mathcal{A}_{i}\mathbf{y}$. As $\mathcal{A}$ is
a piezoelectric-type tensor, each slice $\mathcal{A}_{i}$ is symmetric, and as
$\mathcal{A}\in\mathcal{A}^{I}$, the slice $\mathcal{A}_{i}$ belongs to the symmetric interval matrix
$(\mathcal{A}^{I})_{i}:=[\underline{\mathcal{A}}_{i},\overline{\mathcal{A}}_{i}]$. By
Lemma \ref{l2.2} and Corollary \ref{c4.1},
$$\big|\mathbf{y}^{\top}\mathcal{A}_{i}\mathbf{y}\big|\leq\rho(\mathcal{A}_{i})\leq
\rho((\mathcal{A}_c)_{i})+\rho((\mathcal{A}_{\Delta})_{i}).
$$
Consequently,
$$
|\lambda_C(\mathcal{A})|\leq\sqrt{\sum_{i=1}^{n}\big(\rho((\mathcal{A}_c)_{i})+\rho((\mathcal{A}_{\Delta})_{i})\big)^{2}},$$
which yields the assertion.
\end{proof}

\section{Applications and Examples}
\setcounter{section}{5}
We now illustrate the bounds obtained in Section 4 by concrete examples.
\begin{example}
Consider a symmetric interval tensor $\mathcal{A}^I = [\mathcal{A}_c-\mathcal{A}_{\Delta}, \mathcal{A}_c+\mathcal{A}_{\Delta}]$ in $T_{3,2}$, where
$$(\mathcal {A}_c)_{1}=
\begin{pmatrix}
2&-1\\
-1&3
\end{pmatrix},\qquad
(\mathcal {A}_c)_{2}=
\begin{pmatrix}
1&\frac12\\
\frac12&2
\end{pmatrix},
$$
$$(\mathcal {A}_\Delta)_{1}=
\begin{pmatrix}
\frac15&\frac1{10}\\
\frac1{10}&\frac15
\end{pmatrix},\qquad
(\mathcal {A}_\Delta)_{2}=
\begin{pmatrix}
\frac3{10}&\frac1{10}\\
\frac1{10}&\frac25
\end{pmatrix}
$$
are symmetric matrices, so for all $i\in[2]$,
$$S(\mathcal{A}_c)_i=(\mathcal{A}_c)_{i},\qquad
S(\mathcal{A}_\Delta)_i=(\mathcal{A}_\Delta)_{i}.$$
We compute
$$P(\mathcal{A}_c)=
\begin{pmatrix}
3&-\frac12\\
-\frac12&5
\end{pmatrix},
\qquad
P(\mathcal{A}_\Delta)=
\begin{pmatrix}
\frac12&\frac15\\
\frac15&\frac35
\end{pmatrix}.
$$
The eigenvalues of the matrix $P(\mathcal{A}_c)$ are
$$\lambda_{\min}(P(\mathcal{A}_c))=4-\frac{\sqrt5}{2},\qquad
\lambda_{\max}(P(\mathcal{A}_c))=4+\frac{\sqrt5}{2},$$
and
$$\rho(P(\mathcal{A}_c))=4+\frac{\sqrt5}{2}.$$
The eigenvalues of the matrix $P(\mathcal{A}_\Delta)$ are
$$\lambda_{\min}(P(\mathcal{A}_\Delta))=\frac{11-\sqrt{17}}{20},\qquad
\lambda_{\max}(P(\mathcal{A}_\Delta))=\frac{11+\sqrt{17}}{20},$$
and
$$\rho(P(\mathcal{A}_\Delta))=\frac{11+\sqrt{17}}{20}.$$
By Theorem \ref{th4.1}, all H-eigenvalues satisfy
$$\lambda_{\min}(P(\mathcal {A}_c))-\rho(P(\mathcal {A}_\Delta)) \leq \lambda_H(\mathcal {A})\leq \lambda_{\max}(P(\mathcal{A}_c))+\rho(P(\mathcal{A}_\Delta)),$$
that is,
$$\frac{69-10\sqrt5-\sqrt{17}}{20}
\leq \lambda_H(\mathcal{A})\leq
\frac{91+10\sqrt5+\sqrt{17}}{20}.$$
By Corollary \ref{c4.3},
$$\rho_H(\mathcal{A})\leq \rho(P(\mathcal{A}_c))+\rho(P(\mathcal{A}_\Delta))
=\frac{91+10\sqrt5+\sqrt{17}}{20}.$$
For the Z-spectral radius, we compute the spectral radius of each slice,
$$\rho(S(\mathcal{A}_c)_1)=\frac{5+\sqrt5}{2},\qquad\rho(S(\mathcal{A}_\Delta)_1)=\frac3{10},$$
$$\rho(S(\mathcal{A}_c)_2)=\frac{3+\sqrt2}{2},\qquad\rho(S(\mathcal{A}_\Delta)_2)=\frac{7+\sqrt5}{20}.$$
By Theorem \ref{th4.2},
$$\rho_Z(\mathcal{A})\leq\sqrt{\left(\frac{5+\sqrt5}{2}+\frac3{10}\right)^2+\left(\frac{3+\sqrt2}{2}+\frac{7+\sqrt5}{20}\right)^2},$$
which simplifies to
$$\rho_Z(\mathcal{A})\leq\frac1{20}\sqrt{5210+740\sqrt2+1194\sqrt5+20\sqrt{10}}.$$
Also, since
$$\lambda_{\min}(S(\mathcal{A}_c)_1)-\rho(S(\mathcal{A}_\Delta)_1)=\frac{22-5\sqrt5}{10}>0,$$
$$\lambda_{\min}(S(\mathcal{A}_c)_2)-\rho(S(\mathcal{A}_\Delta)_2)=\frac{23-10\sqrt2-\sqrt5}{20},$$
and
$$\frac{22-5\sqrt5}{10}>\frac{23-10\sqrt2-\sqrt5}{20},$$
by Theorem \ref{th4.3},
$$\rho_Z(\mathcal{A})\geq \frac{22-5\sqrt5}{10}.$$
Hence
$$\frac{22-5\sqrt5}{10} \leq \rho_Z(\mathcal{A})\leq\frac1{20}\sqrt{5210+740\sqrt2+1194\sqrt5+20\sqrt{10}}.$$
If the symmetric subfamily of $\mathcal{A}^I$ is regarded as an interval piezoelectric-type tensor, then by Theorem \ref{thm4.4} its C-spectral radius satisfies
$$\rho_C(\mathcal{A})\leq\frac1{20}\sqrt{5210+740\sqrt2+1194\sqrt5+20\sqrt{10}}.$$
\end{example}
Z-eigenvalues are exactly the critical values of the multilinear form $\mathcal{A}\mathbf{x}^m$ on the unit sphere. Therefore, the Z-spectrum intervals given by Theorem \ref{th4.2} and \ref{th4.3} can be used to estimate the lower and upper bounds and the range of critical values of an interval tensor family under spherical constraints, with direct applications in polynomial optimization, tensor complementarity problems, and stability analysis of nonlinear systems.

The largest C-eigenvalue of a piezoelectric-type tensor corresponds to the highest piezoelectric coupling constant of the material. In practice, material parameters carry measurement errors or interval uncertainty. The upper bound for the C-spectral radius given by Theorem \ref{thm4.4} can be directly computed from the spectral radii of the slice matrices, and can therefore be used for robust evaluation and conservative design of piezoelectric material performance.

The next example demonstrates how the sufficient condition of Corollary \ref{c4.2} is checked in practice.
\begin{example}
Consider a symmetric interval tensor $\mathcal{A}^I = [\mathcal{A}_c-\mathcal{A}_{\Delta}, \mathcal{A}_c+\mathcal{A}_{\Delta}]$ in $T_{3,2}$, where
$$(\mathcal{A}_c)_{1}=
\begin{pmatrix}
4&-1\\
-1&5
\end{pmatrix},\qquad
(\mathcal{A}_c)_{2}=
\begin{pmatrix}
3&-\frac12\\
-\frac12&6
\end{pmatrix},$$
and
$$(\mathcal{A}_\Delta)_{1}=
\begin{pmatrix}
\frac15&\frac1{10}\\
\frac1{10}&\frac15
\end{pmatrix},\qquad
(\mathcal{A}_\Delta)_{2}=
\begin{pmatrix}
\frac3{10}&\frac1{10}\\
\frac1{10}&\frac25
\end{pmatrix}.$$
Then
$$(\overline{\mathcal{A}})_{1}=
\begin{pmatrix}
\frac{21}{5}&-\frac9{10}\\
-\frac9{10}&\frac{26}{5}
\end{pmatrix},\qquad
(\overline{\mathcal A})_{2}=
\begin{pmatrix}
\frac{33}{10}&-\frac25\\
-\frac25&\frac{32}{5}
\end{pmatrix}.$$
All off-diagonal entries are non-positive, so $\mathcal{A}^I$ is an interval Z-tensor.
In this case,
$$P(\mathcal{A}_c)=
\begin{pmatrix}
7&-\frac32\\
-\frac32&11
\end{pmatrix},
\qquad
P(\mathcal{A}_\Delta)=
\begin{pmatrix}
\frac12&\frac15\\
\frac15&\frac35
\end{pmatrix}.$$
Thus,
$$\lambda_{\min}(P(\mathcal{A}_c))=\frac{13}{2},\qquad
\lambda_{\max}(P(\mathcal{A}_c))=\frac{23}{2},$$
$$\rho(P(\mathcal{A}_c))=\frac{23}{2},\qquad\rho(P(\mathcal{A}_\Delta))=\frac{11+\sqrt{17}}{20}.$$
Therefore,
$$\lambda_{\min}(P(\mathcal{A}_c))-\rho(P(\mathcal{A}_\Delta))=\frac{13}{2}-\frac{11+\sqrt{17}}{20}=\frac{119-\sqrt{17}}{20}>0.$$
According to the criterion in Corollary \ref{c4.2}, $\mathcal{A}^I$ is an interval strong M-tensor. Moreover, by Theorem \ref{th4.1},
$$\frac{119-\sqrt{17}}{20}\leq \lambda_H(\mathcal{A})\leq\frac{241+\sqrt{17}}{20},$$
that is, all H-eigenvalues are positive, which is consistent with Lemma \ref{l2.1}.
%the conclusion that a Z-tensor is a strong M-tensor if and only if all its H-eigenvalues are positive.
\end{example}
Strong M-tensors play an important role in tensor complementarity problems, multilinear systems
$$\mathcal{A}\mathbf{x}^{m-1}=\mathbf{b}$$
and related optimization problems. In practice, data often contain interval uncertainty, so it is crucial to determine whether all members of an interval tensor are strong M-tensors. Theorem \ref{th4.1} and Corollary \ref{c4.2} reduce this problem to computing the eigenvalues and spectral radii of the matrices $P(\mathcal{A}_c)$ and $P(\mathcal{A}_\Delta)$, avoiding the need to check $2^n$ extremal tensors one by one, the condition is therefore easy to verify in practice.

\section{Conclusions}
This paper studied bounds of eigenvalues of interval tensors. For even-order symmetric interval tensors, we constructed extremal tensors, we constructed extremal tensors according to the sign patterns of the eigenvectors and established tight enclosures for the H-eigenvalues of the whole family. For nonnegative interval tensors, the upper bound of the H-eigenvalues is attained at the upper bound tensor of the interval, while the lower bound maybe not attainable. For symmetric interval tensors, the minimal and maximal Z-eigenvalues of the family were exactly characterized. As the tight enclosures and the exact extremal values involve exponentially many extremal tensors, we proposed a slice-symmetrization technique for third-order interval tensors and derived bounds of the H-eigenvalues, the Z-spectral radius and the C-spectral radius which depend only on the eigenvalues and spectral radii of the centre and radius matrices built from the frontal slices. These bounds are computable in polynomial time and apply to interval tensors with arbitrary entry-dependent intervals. As direct consequences, we obtained a checkable sufficient condition for an interval Z-tensor to be an interval strong M-tensor, which is relevant to the solvability of tensor complementarity problems and multilinear systems under interval uncertainty, and an upper bound for the C-spectral radius of piezoelectric-type interval tensors, which supports the conservative design and robust evaluation of piezoelectric materials. Numerical examples illustrated the effectiveness of the proposed bounds.

Possible directions for future research include the extension of the slice-symmetrization technique to interval tensors of higher order, the construction of sharper lower bounds for the Z-spectral radius without requiring the positive semi-definiteness of the slices, and the design of efficient algorithms for computing the extremal eigenvalue bounds of general interval tensors.

\section*{Competing interest}
The author declares that he has no known competing financial interests or personal relationships that could have appeared to influence the work reported in this paper.

\section*{Availability of data and materials}
This manuscript has no associated data or the data will not be deposited. [Authors   comment: This is a theoretical study and there are no external data associated with the manuscript].
\section*{Funding}

%\section*{Declaration of competing interest}

%\section*{Acknowledgements}

%\bibliographystyle{elsarticle-num}
%\bibliography{psdt}

\end{document}